\documentclass[11pt,a4paper]{article}
\usepackage[T1]{fontenc}
\usepackage{lmodern}
\usepackage{amsmath,amssymb,amsthm,mathtools,enumitem,microtype}
\usepackage[margin=29mm]{geometry}
\usepackage[hidelinks]{hyperref}
\setlist[enumerate]{label=(\roman*),ref=(\roman*),leftmargin=2em,itemsep=2pt,topsep=5pt}
\setlist[itemize]{leftmargin=1.5em,itemsep=2pt,topsep=5pt}
\newtheorem{theorem}{Theorem}[section]
\newtheorem{proposition}[theorem]{Proposition}
\newtheorem{lemma}[theorem]{Lemma}
\newtheorem{corollary}[theorem]{Corollary}
\theoremstyle{remark}

\newcommand{\var}{\mathsf V}
\newcommand{\Reg}{\operatorname{Reg}}
\newcommand{\bu}{\mathbf{u}}
\newcommand{\bv}{\mathbf{v}}
\newcommand{\bw}{\mathbf{w}}
\newcommand{\bp}{\mathbf{p}}
\newcommand{\bq}{\mathbf{q}}
\newcommand{\br}{\mathbf{r}}

\newcommand{\bt}{\mathbf{t}}
\newcommand{\bh}{\mathbf{h}}

\newcommand{\K}{\mathcal K}
\newcommand{\M}{\mathcal M}
\newcommand{\U}{\mathcal U}
\newcommand{\V}{\mathcal V}
\newcommand{\W}{\mathcal W}

\hypersetup{pdftitle={Preservation of the finite basis property under regularization of semirings},
  pdfauthor={},pdfsubject={Semiring varieties and regular identities}}
\title{\Large\bfseries Preservation of the finite basis property\\under regularization of semirings}
\author{Zidong Gao\thanks{School of Mathematics, Northwest University, Xi'an 710127, Shaanxi, People's Republic of China. Email: \href{mailto:zidonggao@yeah.net}{zidonggao@yeah.net}.}}

\date{}
\begin{document}
\maketitle
\begin{abstract}
The regularization of a variety is the variety defined by all its regular identities, that is, identities whose two sides involve the same variables.
Using only equational deduction, we prove that a variety of semirings is finitely based if and only if its regularization is finitely based.
It follows that adjoining to any semiring a new element that is absorbing for both addition and multiplication preserves the finite basis property.

\end{abstract}

\section{Introduction}

A \emph{variety} is a class of algebras closed under taking subalgebras, homomorphic images, and arbitrary direct products. By Birkhoff's theorem, a class of algebras is a variety if and only if it can be defined by a set of identities. Such a set is called an \emph{equational basis}. A variety is \emph{finitely based} if it admits a finite equational basis; otherwise, it is \emph{nonfinitely based}. An algebra has the corresponding property if its generated variety does. The finite basis problem asks which algebras or varieties have this property.

An identity is \emph{regular} if both sides involve the same set of variables; otherwise, it is \emph{nonregular}.
A variety is \emph{regular} if all its identities are regular; otherwise it is \emph{nonregular}.
A variety is \emph{strongly nonregular} if it satisfies an identity
$\bp(x,y)\approx x$ in which both $x$ and $y$ occur in $\bp$.
The \emph{regularization} $\Reg(\V)$ of a variety $\V$ is the variety defined by all regular identities satisfied by $\V$.

The study of regular identities is closely connected with P{\l}onka's work on sums of algebras. In 1967, P{\l}onka introduced a construction that combines algebras along a semilattice direct system~\cite{Plonka1967}; it preserves the regular identities shared by the components. His representation theorem~\cite{Plonka1969} describes regularizations of strongly nonregular varieties as such sums.

For varieties without nullary operations, Dudek and
Graczy{\'n}ska~\cite{DudekGraczynska1981} proved that the
regularization of a nonregular variety $\V$ covers $\V$
(see also \cite[Theorem~1 and Corollary~1]{Graczynska1983}).
Thus adjoining any one nonregular identity of $\V$ to a basis for
$\Reg(\V)$ gives a basis for $\V$. In particular, if $\Reg(\V)$
is finitely based, then so is $\V$.

Conversely, if $\V$ is finitely based, must $\Reg(\V)$ be
finitely based? Graczy{\'n}ska~\cite[Theorem~3]{Graczynska1983}
answered this question affirmatively for strongly nonregular varieties of finite
type without nullary operations. For semigroups, adjoining a zero preserves finite
basability by a result of Mel'nik~\cite[Theorem~4]{Melnik1970}
(see \cite[Sect.~3]{Volkov2001}). This gives the corresponding
result for semigroup varieties, since adjoining a zero preserves
exactly the regular identities.

In general, the answer is negative. Graczy{\'n}ska, Kelly, and
Winkler~\cite{GKW1986} gave an example of a finitely based variety
whose regularization is nonfinitely based.
The aim of this paper is to study the regularization problem for semirings.

A \emph{semiring} is an algebra $(S,+,\cdot)$ such that
the additive reduct $(S,+)$ is a commutative semigroup, the
multiplicative reduct $(S,\cdot)$ is a semigroup, and it satisfies
\[
x(y+z)\approx xy+xz,\qquad (x+y)z\approx xz+yz.
\]
A semiring satisfying $x+x\approx x$ is called an \emph{additively
idempotent semiring}.

The finite basis problem for semirings has its roots in the work
of Aceto, \'Esik and Ing\'olfsd\'ottir~\cite{AcetoEsikIngolfsdottir2003},
who showed that the max-plus semiring $(\mathbb{N}, \max, +, 0)$
has no finite equational basis. The finite case was settled by
Dolinka~\cite{Dolinka2007}, who constructed the first example of a
finite nonfinitely based semiring~$\Sigma_7$, a seven-element
semiring formed by binary relations on a two-element set.

Subsequent work proceeded by order. Shao and Ren~\cite{ShaoRen2015} established that every additively idempotent semiring of order two generates a finitely based variety. Wang et al.~\cite{WangWangLiYin2026} generalized this result to all semirings of order two. Zhao et al.~\cite{Zhao2020} showed that there are, up to isomorphism, 61 additively idempotent semirings of order three, denoted by $S_k$ $(1\leq k\leq 61)$, all of which are finitely based with the possible exception of $S_7$. Jackson, Ren and Zhao~\cite{JacksonRenZhao2022} later proved that
$S_7$ itself is nonfinitely based, and that $S_7$ can transmit
this property to many other finite semirings, including the semiring $B_2^1$ whose multiplicative reduct is the six-element
Brandt monoid. Volkov~\cite{Volkov2021} independently
resolved the finite basis problem for $B_2^1$ and $\Sigma_7$ by a different method.
A series of papers~\cite{GaoJacksonRenZhao2025,Ren2025I,Ren2025III,Ren2025IV,Shaprynskii2024,Shaprynskii2026,Yue2026}
has been devoted to the finite basis problem for additively idempotent semirings of
order four.

The finite basis problem has also been settled for several special
classes of semirings.
Ren, Zhao and Wang~\cite{RenZhaoWang2017} show that every additively idempotent semiring satisfying $x^3\approx x$ is finitely based.
Gusev and Volkov~\cite{GusevVolkov2026} completed the
classification of endomorphism semirings of finite chains with respect to
finite basability. Later, Dolinka, Gusev and Volkov~\cite{DolinkaGusevVolkov2025}
fully resolved the problem for endomorphism semirings of finite semilattices
$\mathcal{A}$, proving that $\operatorname{End}(\mathcal{A})$ is
finitely based if and only if $|\mathcal{A}|\le 2$.
Gao and Ren~\cite{GaoRen2026} showed that
every finite $3$-nilpotent flat semiring is finitely based.
Gao, Ren, Shao and Yue~\cite{GaoRenShaoYue2026} showed that the power semiring
$\mathcal{P}(G)$ over a finite group $G$ is finitely based if and
only if $|G|\leq 2$.

Let $\mathsf{V}(\K)$ denote the variety generated by a class
$\K$ of algebras; in particular, $\mathsf{V}(S)$ is the variety
generated by a single algebra $S$.
The join $\U \vee \V$ of varieties $\U$ and $\V$
denotes the smallest variety containing both $\U$ and $\V$.

Let $M_2$ be the two-element semiring whose two operations are
both the join operation of a two-element chain $0<1$; its Cayley
tables are
\[
\begin{array}{c|cc}
+ & 0 & 1\\ \hline
0 & 0 & 1\\
1 & 1 & 1
\end{array}
\qquad
\begin{array}{c|cc}
\cdot & 0 & 1\\ \hline
0 & 0 & 1\\
1 & 1 & 1
\end{array}
\]
By \cite[Lemma 1.1]{ShaoRen2015}, an identity holds in $M_2$ exactly when it is
regular. Then we establish the following lemma.
\begin{lemma}\label{lem:regularization}
For every semiring variety $\V$,
$\Reg(\V)=\V\vee\var(M_2)$.
\end{lemma}

For a semiring $S$, let $S^\infty$ be obtained by adjoining a new
element $\infty$ that absorbs both operations. As observed in
\cite[Proposition~4.9]{Gao2026},
\[
 \var(S^\infty)=\var(S,M_2)=\Reg(\var(S)).
\]
This gives a concrete algebraic interpretation of regularization
for semirings. It also motivates the question posed in
\cite[Problem~6.3]{Gao2026}: is $S^\infty$ finitely based whenever
$S$ is finitely based?  The following theorem answers this question affirmatively.

\begin{theorem}\label{thm:main}
A semiring variety $\V$ is finitely based if and only if
$\Reg(\V)$ is finitely based.
\end{theorem}

In particular, we have the following corollary.

\begin{corollary}\label{cor:semirings}
For every semiring $S$, the following conditions are equivalent:
\begin{enumerate}
\item $S$ is finitely based;
\item $S^\infty$ is finitely based;
\item $\var(S,M_2)$ is finitely based.
\end{enumerate}
\end{corollary}

Sect.~\ref{sec:preliminaries} describes equational derivations and gives a direct proof of the covering property for any variety of algebras. In Sect.~\ref{sec:proof} we reduce a finite basis to regular identities and absorption identities, and then replace the latter by finitely many regular consequences, thereby proving Theorem~\ref{thm:main}.

\section{Preliminaries}\label{sec:preliminaries}

We use the standard terminology of universal algebra; see
\cite{BurrisSankappanavar1981}. All equational consequences below
are taken among semirings.

Let $X$ be a countably infinite set of variables, and let $X^+$
be the free semigroup over $X$. Write $X^*=X^+\cup\{\varepsilon\}$, where $\varepsilon$ is the empty word. Terms are denoted by
bold lowercase letters $\bu,\bv,\bw,\ldots$, and variables by
ordinary lowercase letters $x,y,z,\ldots$.

Let $\M_f(X^+)$ be the set of finite nonempty multisets
of words in $X^+$. Define addition to be union and multiplication
to be elementwise concatenation. With these operations,
$\M_f(X^+)$ is the free semiring over $X$.
Thus a \emph{semiring term} (or simply a \emph{term}) is precisely
an element of $\M_f(X^+)$.
For convenience,
write each multiset as a formal sum of its words, listing each word
as often as it occurs.

Let $\mathbf{u},\mathbf{v}\in \M_f(X^+)$. By the distributive law, $\mathbf{u}$ is
a \emph{subterm} of $\mathbf{v}$ if $\mathbf{v}$ can be written as
\[
  \mathbf{v}=\mathbf{p}\mathbf{u}\mathbf{q}+\mathbf{w},
\]
where $\mathbf{p},\mathbf{q}\in X^*$ and $\mathbf{w}\in \M_f(X^+)\cup\{\varnothing\}$.
When $\mathbf{p}=\mathbf{q}=\varepsilon$, that is, $\mathbf{v}=\mathbf{u}+\mathbf{w}$, we say that
$\mathbf{u}$ is an \emph{additive subterm} of $\mathbf{v}$.
Furthermore, if $\mathbf{w}\neq \varnothing$, $\mathbf{u}$ is a
\emph{proper additive subterm} of $\mathbf{v}$.

The \emph{content} $c(\mathbf{u})$ of a term $\mathbf{u}$ is the set of variables occurring in it. A \emph{substitution} is an endomorphism of $\M_f(X^+)$.
For a term $\mathbf{u}$, the notation $\mathbf{u}_y(\mathbf{w})$ denotes the term obtained by replacing \emph{every} occurrence of $y$ in $\mathbf{u}$ by $\mathbf{w}$; this is the substitution that sends $y$ to $\mathbf{w}$ and fixes all other variables.

An identity $\bu\approx\bv$ holds in a semiring $S$ if
$\varphi(\bu)=\varphi(\bv)$ for every homomorphism
$\varphi\colon\M_f(X^+)\to S$. We write
$\Sigma\vdash\bu\approx\bv$ if $\bu\approx\bv$ follows from
$\Sigma$, that is, for every semiring $S$, if $S$
satisfies every identity in $\Sigma$, then $S$ satisfies the identity
$\bu\approx\bv$.

Using the subterm relation in semirings, the following lemma specializes the description of equational
derivations in \cite[Chap.~II, \S14, Exercise~11]{BurrisSankappanavar1981}
to semirings. The special case of additively idempotent semirings appears in
\cite[Lemma~2]{Dolinka2007}.

\begin{lemma}\label{lem:derivation}
A nontrivial identity $\bu\approx \bv$ follows from a set $\Sigma$ of semiring identities if
and only if there exist terms $\bt_1, \bt_2, \ldots, \bt_n \in \M_f(X^+)$ ($n\geq 2$) such that $\bu = \bt_1$, $\bv = \bt_n$ and, for each $1 \leq i < n$, there are $\bu_i\approx \bv_i \in \Sigma\cup \Sigma^{-1}$
and a substitution $\varphi_i$ such that
\[
 \bt_i = \bp_i\varphi_i(\bu_i)\bq_i + \br_i, \quad \bt_{i+1} = \bp_i\varphi_i(\bv_i)\bq_i + \br_i
\]
for some $\bp_i, \bq_i\in X^*$ and $\br_i\in \M_f(X^+)\cup \{\varnothing\}$.
\end{lemma}

The next proposition establishes the covering property for any nonregular variety
(see \cite[Theorem~1 and Corollary~1]{Graczynska1983}).
For the sake of self-containedness, we give a simple and direct proof
from the perspective of equational deduction, and we remove the
restriction that there be no nullary operation symbols.

\begin{proposition}\label{lem:reflection}
Let $\V$ be a nonregular variety. Then adjoining
any one nonregular identity of $\V$ to a basis for $\Reg(\V)$
gives a basis for $\V$. Therefore, $\Reg(\V)$ covers $\V$, and $\V$
is finitely based whenever $\Reg(\V)$ is finitely based.
\end{proposition}

\begin{proof}
Let $\Sigma$ be a basis for $\Reg(\V)$, and let $\eta$ be any nonregular identity hold in $\V$.
We shall prove that $\Sigma\cup \{\eta\}$ is an identity basis for $\V$.

Choose a variable occurring on only one side of $\eta$. Rename it as
$y$, and replace all the remaining variables by $x$. Reversing the sides
if necessary, we obtain
\begin{equation}\label{eq:pxyqx}
  \bp(x,y)\approx\bq(x),
\end{equation}
where $y$ occurs in $\bp$, but $x$ need not occur in either term.
Write $\Sigma_1$ for $\Sigma$ together with~\eqref{eq:pxyqx}.
Since the identity~\eqref{eq:pxyqx} is derived from $\eta$,
it suffices to verify that every nonregular identity $\bu\approx\bv$ of $\V$ is derivable from $\Sigma_1$.
Consider the following three cases.

\medskip
\noindent
\textbf{Case 1.} $c(\bu)$ and $c(\bv)$ are comparable. After reversing the sides if necessary, assume that
$c(\bv)\subsetneq c(\bu)$. Define substitutions $\alpha$ and $\beta$, respectively, by
\[
  \alpha(y)=\bp(\bv,y),\qquad \beta(y)=\bq(\bv)
\]
for all $y\in c(\bu)\setminus c(\bv)$ and fixing all variables in $c(\bv)$.
Both substitutions fix $\mathbf{v}$, so $\alpha(\mathbf{u}) \approx \mathbf{v}$ and $\beta(\mathbf{u}) \approx \mathbf{v}$ hold in $\mathcal{V}$; hence $\alpha(\mathbf{u}) \approx \beta(\mathbf{u})$ holds in $\mathcal{V}$. The substitution $\alpha$ retains every $y\in c(\bu)\setminus c(\bv)$, whereas $\beta$ removes them all. Thus
$c(\alpha(\bu))=c(\bu)$ and $c(\beta(\bu))=c(\bv)$.
In the chain
\[
  \bu\approx\alpha(\bu)\approx\beta(\bu)\approx\bv,
\]
the first and last identities are regular identities of $\V$,
so they follow from $\Sigma$. The middle one follows from~\eqref{eq:pxyqx}, by replacing each inserted term $\bp(\bv,y)$ by $\bq(\bv)$.
By Lemma~\ref{lem:derivation}, $\Sigma_1\vdash \bu\approx \bv$.

\medskip
\noindent
\textbf{Case 2.} $c(\bu)$ and $c(\bv)$ are incomparable, and the signature contains an operation $f$ of arity at least two.
Since $c(\bu)\neq c(\bv)$, we may assume without loss of generality that $c(\bu)\setminus c(\bv)\neq \varnothing$, and choose $y\in c(\bu)\setminus c(\bv)$. Using $f$, we can construct a term $\br$ such that
\[
c(\br) = \{y\}\cup \bigl( c(\bv)\setminus c(\bu)\bigr).
\]
Replacing $y$ by $\br$ in $\bu$, we obtain $\bw$. This substitution
fixes $\bv$, so $\bw\approx\bv$ and hence $\bw\approx\bu$
hold in $\V$. Since $c(\bw)=c(\bu)\cup c(\bv)$, both identities $\bw\approx \bu$ and $\bw\approx \bv$
follow from $\Sigma_1$ by Case~1.
Thus $\bu\approx \bv$ is derived from $\Sigma_1$.

\medskip
\noindent
\textbf{Case 3.} $c(\bu)$ and $c(\bv)$ are incomparable, and every
operation has arity at most one. Then $\bu=\bu(x)$ and $\bv=\bv(y)$, where $c(\bu) = \{x\}$, $c(\bv) = \{y\}$ and $x\neq y$.
Suppose first that the signature contains a nullary
operation symbol $e$.
Substituting $x$ by $e$, or $y$ by $e$, or both, respectively, yields
\[
  \bu(x)\approx\bv(e),
  \quad
  \bu(e)\approx\bv(y),
  \quad
  \bu(e)\approx \bv(e)
\]
in $\V$.
The first two identities follow from $\Sigma_1$ by Case~1,
and the last one is regular, so it follows from $\Sigma\subseteq\Sigma_1$.
Therefore, we deduce that
\[
  \bu = \bu(x)\approx\bv(e)\approx\bu(e)\approx\bv(y) = \bv.
\]
Hence $\bu\approx \bv$ is derived from $\Sigma_1$.

Now suppose that the signature has no nullary operation
symbols.
Every term contains exactly one distinct variable, so
\eqref{eq:pxyqx} has the form $\bp(y)\approx\bq(x)$.
Renaming the variables $x$ and $y$ yields $\bp(x)\approx\bq(y)$. Consider the chain
\[
  \bu(x)
  \approx\bu(\bp(x))
  \approx\bu(\bq(y))
  \approx\bv(y).
\]
The first identity holds in $\V$ because both sides are
equal to $\bv(y)$ there.
The last identity is obtained from
$\bu(x)\approx\bv(y)$ by substituting $\bq(y)$ for $x$.
These two identities are regular, so they follow from
$\Sigma$.
The middle identity follows from
$\bp(x)\approx\bq(y)$.
Thus $\bu(x)\approx \bv(y)$ is derived $\Sigma_1$.
This completes Case~3.

We have proved that $\Sigma\cup\{\eta\}$ is a basis for $\V$.
In particular, $\V$ is finitely based whenever $\Reg(\V)$
is finitely based.

To see the covering property, suppose
$\V\subseteq\W\subsetneq\Reg(\V)$. Then some identity~$\eta$ fails in $\Reg(\V)$ but holds in $\W$, and hence
holds in $\V$.
The above argument shows that $\W=\V$. This proves that
$\Reg(\V)$ covers $\V$.
\end{proof}

\section{Proof of the main theorem}\label{sec:proof}
If a semiring variety $\V$ is regular, then $\Reg(\V)=\V$. For nonregular $\V$,
Proposition~\ref{lem:reflection} gives one direction of
Theorem~\ref{thm:main}. We prove the other by constructing a
finite regular basis for $\Reg(\V)$ from a finite basis for $\V$.
The first lemma puts the given basis in a convenient form.

An \emph{absorption (semiring) identity} is an identity of the form
\[
\bu +\bv \approx \bu,
\]
 where $\bu,\bv\in \M_f(X^+)$.

\begin{lemma}\label{lem:reduction}
Every finite set of semiring identities is equivalent to a finite
set consisting of regular identities and absorption identities.
\end{lemma}

\begin{proof}
Let $\Sigma$ be a finite set of semiring identities.
Keep the regular identities in $\Sigma$. Let $\bu\approx \bv$ be a nonregular identity in $\Sigma$.

We first treat the comparable case $c(\bv)\subsetneq c(\bu)$, after reversing sides if necessary.
Choose $x\in c(\bv)$.
Define substitutions $\alpha$ and $\beta$ by
\[
  \alpha(y)=y+x,\qquad \beta(y)=x,
\]
for all $y\in c(\bu)\setminus c(\bv)$, and let both fix every other variable.
Then  $c(\alpha(\bu))=c(\bu)$ and $c(\beta(\bu))=c(\bv)$.
Since $\alpha$ and $\beta$ preserve $\bv$, the original identity $\bu\approx \bv$ implies the two regular identities
\begin{gather}
\bu\approx\alpha(\bu),\label{eq:uau}\\
 \bv\approx\beta(\bu)\label{eq:vbu}.
\end{gather}

In expanding $\alpha(\bu)$, choosing $x$ at every replaced
position gives one copy of the corresponding word of $\beta(\bu)$
for each word occurrence in $\bu$. At least one position was
replaced, so there are additional summands. Thus $\beta(\bu)$
is a proper additive subterm of $\alpha(\bu)$, and hence
\begin{equation}\label{eq:uuw}
 \alpha(\bu)=\beta(\bu)+\bw,
\end{equation}
for some $\bw\in \M_f(X^+)$.
Thus
\[
\bv \approx \bu
\overset{\eqref{eq:uau}}{\approx} \alpha(\bu)
\overset{\eqref{eq:uuw}}{=} \beta(\bu)+\bw
\overset{\eqref{eq:vbu}}{\approx} \bv+\bw.
\]
Therefore, $\bu\approx \bv$ yields  two regular identities~\eqref{eq:uau} and~\eqref{eq:vbu} and the absorption identity
\begin{equation}\label{eq:vvw}
\bv\approx \bv+\bw.
\end{equation}
Conversely, the identities~\eqref{eq:uau}, \eqref{eq:vbu} and~\eqref{eq:vvw} give
\[
 \bu\overset{\eqref{eq:uau}}{\approx}\alpha(\bu)
\overset{\eqref{eq:uuw}}{=}\beta(\bu)+\bw
 \overset{\eqref{eq:vbu}}{\approx}\bv+\bw
 \overset{\eqref{eq:vvw}}{\approx}\bv.
\]
This proves the finite reduction in the comparable case.

It remains to reduce the incomparable case to the comparable one.
If $\bu\approx\bv$ has incomparable
contents, choose $x\in c(\bu)\setminus c(\bv)$ and replace $x$
by the sum of $x$ with all variables in $c(\bv)\setminus c(\bu)$.
Let $\alpha$ be this substitution. Since it fixes $\bv$, the
identity $\bu\approx \bv$ is equivalent to
\[
 \alpha(\bu)\approx\bu,\qquad
 \alpha(\bu)\approx\bv,
\]
where $c(\bu),c(\bv)\subsetneq c(\alpha(\bu))$.
Each of these two identities has comparable contents, so the
preceding argument applies to each of them.
\end{proof}

The next lemma starts from an absorption identity $\bu+\bv\approx \bu$ and allows us to add $\varphi(\bv)$ to a term that contains $\varphi(\bu)$ as an additive subterm, provided that all variables of $\varphi(\bv)$ are already present. The key point is that a single finite set of regular identities works for every such substitution and every such term.

\begin{lemma}\label{lem:finite}
For any terms $\bu,\bv$, there is a finite set
$\Gamma=\Gamma(\bu,\bv)$ of regular consequences of
$\bu+\bv\approx\bu$ with the following property. For every
substitution $\varphi$ and every term $\bw$, if $\varphi(\bu)$
is an additive subterm of $\bw$ and
$c(\varphi(\bv))\subseteq c(\bw)$, then
\begin{equation}\label{yields}
\Gamma\vdash \bw\approx\bw+\varphi(\bv).
\end{equation}
\end{lemma}

\begin{proof}
Write $\bw=\varphi(\bu)+\bw'$, where $\bw'$ may be absent.
The case $c(\bv)\subseteq c(\bu)$ is the easiest to handle. In this case the absorption identity
$\bu\approx\bu+\bv$ is regular. Applying $\varphi$ to this identity and adding $\bw'$ if it is present,
we obtain~\eqref{yields} by taking $\Gamma=\{\bu\approx\bu+\bv\}$.

For the general case, we first construct a finite set $\Gamma$ of regular consequences that
gives~\eqref{yields} whenever each variable in $c(\bv)\setminus c(\bu)$
is sent to a variable. We then add two identities for each variable in
$c(\bv)\setminus c(\bu)$ to handle arbitrary substitutions.

\emph{Step 1. Suppose that $\varphi(y)$ is a variable for each
$y\in c(\bv)\setminus c(\bu)$.}
We argue by induction on $m=|c(\bv)\setminus c(\bu)|$ for all pairs
$\bu,\bv$. The case $m=0$ is exactly when $c(\bv)\subseteq c(\bu)$, which was established above. For $m\geq 1$, fix
$y\in c(\bv)\setminus c(\bu)$. Our aim is to make $y$ occur on
the shorter side of an auxiliary absorption identity. This will
reduce $m$ by one.

Fix distinct variables $p,q,r$ outside
$c(\bu)\cup c(\bv)$.
Since $y$ occurs in $\bv$ and $c(\varphi(\bv))\subseteq c(\bw)$,
the variable $\varphi(y)$ occurs in $\bw=\varphi(\bu)+\bw'$.
Consider the following two cases.

\smallskip
\noindent\textbf{Case 1.} $\varphi(y)$ occurs in $\varphi(\bu)$.
Then $\varphi(y)$ occurs in $\varphi(x)$ for some $x\in c(\bu)$. Choose one such
occurrence and write
\[
 \varphi(x)=\bp\,\varphi(y)\,\bq+\mathbf{r},
\]
where $\bp,\bq\in X^*$ and $\br\in \M_f(X^+)\cup \{\varnothing\}$.

Replace $x$ in $\bu\approx \bu+\bv$ by $pyq+r$.
Omit $p$ if $\bp=\varepsilon$, $q$ if $\bq=\varepsilon$,
and $r$ if $\br=\varnothing$. With these omissions understood, the
resulting identity is
\begin{equation}\label{eq:pyqr}
 \bu_x(pyq+r)\approx\bu_x(pyq+r)+\bv_x(pyq+r).
\end{equation}
Let $\psi$ agree with $\varphi$ on $c(\bu)\cup c(\bv)$ and send $p,q,r$ to $\bp,\bq,\br$,
respectively, whenever the corresponding factor is present. Since
$\psi(pyq+r)=\varphi(x)$, we have
\[
\psi(\bu_x(pyq+r)) = \varphi(\bu),\quad \psi(\bv_x(pyq+r)) = \varphi(\bv).
\]
Thus under $\psi$ the shorter side of~\eqref{eq:pyqr} becomes
the additive subterm $\varphi(\bu)$ of $\bw$, and the term to be
added becomes $\varphi(\bv)$. Thus $\bw\approx \bw+\varphi(\bv)$ is derived from~\eqref{eq:pyqr}.

\smallskip
\noindent\textbf{Case 2.} $\varphi(y)$ is absent from $\varphi(\bu)$.
Then some summand of $\bw'$ has the form $\bp\,\varphi(y)\,\bq$.
Add $pyq$ to both sides of the original identity~$\bu\approx \bu+\bv$, omitting $p$ if
$\bp=\varepsilon$ and $q$ if $\bq=\varepsilon$. This gives
\begin{equation}\label{eq:u+pyq}
 \bu+pyq\approx\bu+pyq+\bv.
\end{equation}
Let $\psi$ agree with $\varphi$ on $c(\bu)\cup c(\bv)$ and
send $p$ to $\bp$ and $q$ to $\bq$ whenever the corresponding
factor is present. Then $\psi(pyq)=\bp\,\varphi(y)\,\bq$ is
a summand of $\bw'$, and
\[
\psi(\bu+pyq)=\varphi(\bu)+\bp\,\varphi(y)\,\bq,\qquad
\psi(\bv)=\varphi(\bv).
\]
Thus under $\psi$ the shorter side of~\eqref{eq:u+pyq}
is again an additive subterm of $\bw$. It consists of
$\varphi(\bu)$ and one word occurrence from $\bw'$.
The term to be added is again $\varphi(\bv)$.
Thus $\bw\approx \bw+\varphi(\bv)$  is also derived from~\eqref{eq:u+pyq}.

In both cases $y$ and all the fresh variables used occur on
the left. The variables occurring only on the right are exactly
those in $(c(\bv)\setminus c(\bu))\setminus\{y\}$. Their number is
$m-1$, and $\psi$ agrees with $\varphi$ on each of them. Thus
$\psi$ still sends each of them to a variable.

For our fixed $y$, the list of possible auxiliary identities
is finite. In Case~1 we choose $x\in c(\bu)$ and decide which
of $p,q,r$ to omit. This gives at most $8|c(\bu)|$ identities.
In Case~2 only $p,q$ can be omitted, giving at most four more.
We include all these possibilities so that the list depends
only on $\bu,\bv$, not on $\varphi$ or $\bw$.

For each auxiliary identity on this list, take the finite set of regular
consequences supplied by the induction hypothesis for that identity, and
let $\Gamma$ be the union of all these finite sets. Since the list is
finite, $\Gamma$ is finite. Each auxiliary identity follows from
$\bu\approx\bu+\bv$ by substitution or addition, so every member of
$\Gamma$ is a regular consequence of the original identity.

For any given $\varphi$ and $\bw$, the applicable case selects an auxiliary
identity whose left side under $\psi$ is an additive subterm of $\bw$ and
whose added term under $\psi$ is $\varphi(\bv)$. Since
$c(\varphi(\bv))\subseteq c(\bw)$, the induction hypothesis applies to
this identity, so the corresponding finite set, and hence $\Gamma$, yields
\eqref{yields}. This proves Step~1.

\emph{Step 2. Arbitrary substitutions.}
Fix a variable $z\notin c(\bu)\cup c(\bv)$. For each
$y\in c(\bv)\setminus c(\bu)$, adjoin the following two
identities to $\Gamma$.
\begin{align}
 \bu+\bv+\bv_y(z)&\approx
 \bu+\bv+\bv_y(z)+\bv_y(y+z),\label{eq:closure-add}\\
 \bu+\bv+\bv_y(z)&\approx
 \bu+\bv+\bv_y(z)+\bv_y(yz).\label{eq:closure-mult}
\end{align}
Both identities~\eqref{eq:closure-add} and~\eqref{eq:closure-mult} are regular consequences of $\bu+\bv\approx\bu$.
Indeed, since $y$ does not occur in $\bu$, the absorption
identity $\bu+\bv\approx \bu$ remains applicable with $y$ replaced by $z$, $y+z$,
or $yz$. Thus $\bu$ absorbs each displayed instance of $\bv$,
so each side of~\eqref{eq:closure-add} and~\eqref{eq:closure-mult}
can be reduced to $\bu$ using the original absorption identity.
Furthermore, the identities~\eqref{eq:closure-add} and~\eqref{eq:closure-mult} are regular because both sides have content
$c(\bu)\cup c(\bv)\cup\{z\}$.

Only finitely many identities have been added, so $\Gamma$
is still a finite set of regular consequences of the original
absorption identity~$\bu\approx \bu+\bv$. All deductions established in Step~1
remain valid for this enlarged set.

For each $y\in c(\bv)\setminus c(\bu)$, choose an expression
for $\varphi(y)$ built from variables by addition and multiplication.
We prove~\eqref{yields} by induction on the total number of
operation symbols in these expressions. If the number is zero,
Step~1 applies. Otherwise choose $y$ whose expression contains
an operation. Splitting it at the outermost operation gives
$\varphi(y)=\bp+\bq$ or $\varphi(y)=\bp\bq$.
Let $\varphi_1,\varphi_2$ agree with $\varphi$ except that
they send $y$ to $\bp,\bq$, respectively.

Using the corresponding subexpression for $\bp$ or $\bq$
strictly decreases the total in each case.
Since $y$ is absent from $\bu$, we have
\[
 \varphi_1(\bu)=\varphi_2(\bu)=\varphi(\bu).
\]
Also $c(\varphi_1(\bv)),c(\varphi_2(\bv))\subseteq c(\varphi(\bv))\subseteq c(\bw)$.
Thus $\bw$ satisfies the hypotheses for both shorter
substitutions, and the induction hypothesis gives
\[
 \Gamma\vdash\bw\approx\bw+\varphi_1(\bv),\qquad
 \Gamma\vdash\bw\approx\bw+\varphi_2(\bv).
\]
Add $\varphi_1(\bv)$ to both sides of the second identity
and combine the result with the first to obtain
\begin{equation}\label{yields12v}
\Gamma\vdash \bw\approx\bw+\varphi_1(\bv)+\varphi_2(\bv).
\end{equation}
Take the substitution $\psi$ defined by
sending $y$ to $\bp$, $z$ to $\bq$, and the other original
variables as prescribed by $\varphi$.
Since $y$ is absent from $\bu$ and $z$ is fresh, we have
\[
\psi(\bu)=\varphi(\bu),\quad \psi(\bv) = \varphi_1(\bv), \quad \psi(\bv_y(z))=\varphi_2(\bv).
\]
Also, either $\psi(\bv_y(y+z))=\varphi(\bv)$ or $\psi(\bv_y(yz))=\varphi(\bv)$.
Applying $\psi$ to either~\eqref{eq:closure-add} or~\eqref{eq:closure-mult} and adding $\bw'$ if
present gives
\[
 \Gamma\vdash
 \bw+\varphi_1(\bv)+\varphi_2(\bv)\approx\bw+\varphi_1(\bv)+\varphi_2(\bv)+\varphi(\bv).
\]

By~\eqref{yields12v}, the left side is equivalent to $\bw$.
Adding $\varphi(\bv)$ to both sides of~\eqref{yields12v} shows
that the right side is equivalent to $\bw+\varphi(\bv)$.
This completes the induction
and proves \eqref{yields} for arbitrary substitutions.
\end{proof}

\begin{proof}[Proof of Theorem~\ref{thm:main}]
The regular case is immediate, and Proposition~\ref{lem:reflection}
gives the reverse implication in the nonregular case. Suppose
then that $\V$ is nonregular and finitely based.
Lemma~\ref{lem:reduction} gives a finite basis consisting of a
finite set $\Sigma$ of regular identities and the absorption identities
\[
 \bu_i+\bv_i\approx\bu_i\qquad(1\leq i\leq k).
\]

Choose distinct variables $x,y$ occurring neither in $\Sigma$
nor in any of the absorption identities above.
For each $i$, apply Lemma~\ref{lem:finite} to obtain the four
finite sets
\begin{equation}\label{eq:twoside}
 \Gamma(\bu_i,\bv_i),\quad
 \Gamma(x\bu_i,x\bv_i),\quad
 \Gamma(\bu_i y,\bv_i y),\quad
 \Gamma(x\bu_i y,x\bv_i y).
\end{equation}

Let $\Gamma$ be the union of $\Sigma$ and all the sets
in~\eqref{eq:twoside} for $1\leq i\leq k$. It is easy to see that each of the four
corresponding absorption identities holds in $\V$. Thus $\Gamma$ is a
finite set of regular identities of $\V$. We shall show that it yields
every regular identity of $\V$.

Let $\bu\approx\bv$ be a regular identity of $\V$, and put
$C=c(\bu)=c(\bv)$. By Lemma~\ref{lem:derivation}, there is a
derivation
\begin{equation}\label{deriv:uwiv}
\bu=\bw_0,\bw_1,\ldots,\bw_n=\bv
\end{equation}
from the original basis consisting of $\Sigma$ and the
identities $\bu_i+\bv_i\approx\bu_i$.
We can define a substitution $\psi$ by replacing
every variable outside $C$ throughout the derivation by a fixed
variable in $C$, and hence we get a derivation
\[
\bu = \psi(\bw_0),\psi(\bw_1),\ldots,\psi(\bw_n) = \bv
\]
such that $c(\psi(\bw_i))\subseteq C$.
Therefore, we may assume without loss of generality that, in the
derivation~\eqref{deriv:uwiv}, $c(\bw_i)\subseteq C$ for each
$0\leq i\leq n$.

If some $j$-th step of the derivation~\eqref{deriv:uwiv} uses the absorption identity $\bu_i+\bv_i\approx\bu_i$ and a substitution $\varphi$,
then by Lemma~\ref{lem:derivation}, either
\[
\bw_j = \bp\varphi(\bu_i)\bq+\br,\quad \bw_{j+1} = \bp\varphi(\bu_i)\bq+\bp\varphi(\bv_i)\bq+\br,
\]
or
\[
\bw_j = \bp\varphi(\bu_i)\bq+ \bp\varphi(\bv_i)\bq+ \br,\quad \bw_{j+1} = \bp\varphi(\bu_i)\bq+\br,
\]
where $\bp,\bq\in X^*$ and $\br\in \M_f(X^+)\cup \{\varnothing\}$.
Thus, $\bw_{j+1}$ is obtained from $\bw_j$ by either inserting or deleting a specific concrete term
\begin{equation}\label{eq:step}
  \bv'=\bp\varphi(\bv_i)\bq.
\end{equation}

Let $\bh_j$ be the sum of all terms deleted by absorption in the first $j$ steps,
and omit $\bh_j$ when there have been no deletions. We claim that
\begin{equation}\label{eq:induction}
  \Gamma\vdash\bu\approx\bw_j+\bh_j
  \qquad(0\leq j\leq n).
\end{equation}
We will also show that
\begin{equation}\label{absorb}
\Gamma\vdash\bu+\bv'\approx\bu
\end{equation}
for each  term $\bv'$ inserted as in~\eqref{eq:step}.

We proceed by induction on $j$. For $j=0$, \eqref{eq:induction} holds since $\bw_0=\bu$ and
$\bh_0$ is absent. Suppose it holds for $j<n$. Since $M_2$
satisfies all the identities in $\Gamma$, it also satisfies
the identity in~\eqref{eq:induction}. This identity is therefore
regular, so
\begin{equation}\label{cwhuc}
 c(\bw_j+\bh_j)=c(\bu)=C.
\end{equation}
Consider the step from $\bw_j$ to $\bw_{j+1}$. We have the following three cases.

\smallskip
\noindent\textbf{Case 1.} An identity in $\Sigma$ is used.
Then $\bh_j=\bh_{j+1}$. Since $\Sigma\subseteq\Gamma$, we have
$\Gamma\vdash\bw_j\approx\bw_{j+1}$. Adding $\bh_j$ if present
gives $\Gamma\vdash\bw_j+\bh_j\approx\bw_{j+1}+\bh_{j+1}$.
Combining this with the induction hypothesis gives
\eqref{eq:induction} for $j+1$.

\smallskip
\noindent\textbf{Case 2.} A  term $\bv'$ is deleted.
Then $\bw_j=\bw_{j+1}+\bv'$ and $\bh_{j+1}=\bh_j+\bv'$.
Moving $\bv'$ from one sum to the other leaves the combined sum
unchanged, since
\[
 \bw_{j+1}+\bh_{j+1}=\bw_{j+1}+\bv'+\bh_j=\bw_j+\bh_j.
\]
Thus~\eqref{eq:induction} for $j+1$ follows directly from the
induction hypothesis.

\smallskip
\noindent\textbf{Case 3.} A term $\bv'$ is inserted.
Thus $\bw_{j+1}=\bw_j+\bv'$ and $\bh_{j+1}=\bh_j$.
We check the hypotheses of Lemma~\ref{lem:finite} for the term $\bw_j+\bh_j$.
The required additive subterm $\bp\varphi(\bu_i)\bq$ occurs
in $\bw_j$, and by~\eqref{cwhuc},
\[
 c(\bv')\subseteq c(\bw_{j+1})\subseteq C=c(\bw_j+\bh_j).
\]
If both factors are present, use the last set in~\eqref{eq:twoside},
sending $x$ to $\bp$ and $y$ to $\bq$ and agreeing with $\varphi$
on $c(\bu_i)\cup c(\bv_i)$. If only $\bp$ is present, use
the second set, and if only $\bq$ is present, use the third.
If both factors are absent, use the first set. In each case,
Lemma~\ref{lem:finite} gives
\begin{equation}\label{eq:absorb}
\Gamma\vdash\bw_j+\bh_j\approx\bw_j+\bh_j+\bv'  = \bw_{j+1}+\bh_{j+1}.
\end{equation}
 Combining this with the induction hypothesis proves~\eqref{eq:induction} for $j+1$.

\smallskip
By induction, the derivation~\eqref{eq:induction} holds for all $0\leq j\leq n$.
To prove~\eqref{absorb} for
each insertion in Case~3, we add $\bv'$ to~\eqref{eq:induction} and use
\eqref{eq:absorb} in reverse to obtain
\[
 \Gamma\vdash\bu+\bv'\approx\bw_j+\bh_j+\bv'
                   \approx\bw_j+\bh_j\approx\bu.
\]
This proves the claim about insertions.

Taking $j=n$ in~\eqref{eq:induction} gives
\begin{equation}\label{Guvhn}
\Gamma\vdash\bu\approx\bv+\bh_n.
\end{equation}
If $\bh_n$ is absent, we are done. Otherwise, reverse the
original derivation~\eqref{deriv:uwiv}. Its starting term $\bv$
has content $C$, and each deletion in the original derivation
is an insertion in the reversed one. Applying~\eqref{absorb}
to the reversed derivation therefore gives
$\Gamma\vdash\bv+\bv'\approx\bv$ for every term $\bv'$ recorded
in $\bh_n$. Applying these identities one copy at a time yields
\[
 \Gamma\vdash\bv+\bh_n\approx\bv.
\]
Combining this with~\eqref{Guvhn}, we obtain $\Gamma\vdash\bu\approx\bv$.
Thus $\Gamma$ is a finite basis for $\Reg(\V)$.
\end{proof}


{\small
\begin{thebibliography}{99}
\setlength{\itemsep}{0pt}

\bibitem{AcetoEsikIngolfsdottir2003}
Aceto, L., \'Esik, Z., Ing\'olfsd\'ottir, A.: The max-plus algebra of the natural numbers has no finite equational basis. Theoret. Comput. Sci. \textbf{293}(1), 169--188 (2003)


\bibitem{BurrisSankappanavar1981}
Burris, S., Sankappanavar, H.P.: A Course in Universal Algebra. Graduate Texts in Mathematics, vol. 78. Springer-Verlag, New York (1981)

\bibitem{Dolinka2007}
Dolinka, I.: A nonfinitely based finite semiring. Int. J. Algebra Comput. \textbf{17}(8), 1537--1551 (2007)

\bibitem{DolinkaGusevVolkov2025}
Dolinka, I., Gusev, S.V., Volkov, M.V.: The finite basis problem for the endomorphism semirings of finite semilattices. Bull. Belg. Math. Soc. Simon Stevin \textbf{32}, 657--674 (2025)

\bibitem{DudekGraczynska1981}
Dudek, J., Graczy{\'n}ska, E.: The lattice of varieties of algebras. Bull. Acad. Polon. Sci. S\'er. Sci. Math. \textbf{29}(7--8), 337--340 (1981)

\bibitem{Gao2026}
Gao, Z.D.: A finitely based finite semiring that generates a variety with continuum many subvarieties. Semigroup Forum (2026). \href{https://doi.org/10.1007/s00233-026-10694-8}{https://doi.org/10.1007/s00233-026-10694-8}

\bibitem{GaoJacksonRenZhao2025}
Gao, Z.D., Jackson, M., Ren, M.M., Zhao, X.Z.: The finite basis problem for additively idempotent semirings that relate to $S_7$. Preprint \href{https://arxiv.org/abs/2501.19049}{arXiv:2501.19049} (2025)

\bibitem{GaoRen2026}
Gao, Z.D., Ren, M.M.: The flat semirings with nilpotent multiplicative reducts. Comm. Algebra (2026). \href{https://doi.org/10.1080/00927872.2026.2643791}{https://doi.org/10.1080/00927872.2026.2643791}

\bibitem{GaoRenShaoYue2026}
Gao, Z.D., Ren, M.M., Shao, X.L., Yue, M.Y.: The finite basis problem for the power semirings of finite groups. Preprint \href{https://arxiv.org/abs/2608.15793}{arXiv:2608.15793} (2026)

\bibitem{Graczynska1983}
Graczy{\'n}ska, E.: On regular identities. Algebra Universalis \textbf{17}, 369--375 (1983)

\bibitem{GKW1986}
Graczy{\'n}ska, E., Kelly, D., Winkler, P.: On the regular part of varieties of algebras. Algebra Universalis \textbf{23}, 77--84 (1986)

\bibitem{GusevVolkov2026}
Gusev, S.V., Volkov, M.V.: The finite basis problem for endomorphism semirings of finite chains. Int. J. Algebra Comput. (2026). \href{https://doi.org/10.1142/S0218196726400084}{https://doi.org/10.1142/S0218196726400084}

\bibitem{JacksonRenZhao2022}
Jackson, M., Ren, M.M., Zhao, X.Z.: Nonfinitely based ai-semirings with finitely based semigroup reducts. J. Algebra \textbf{611}, 211--245 (2022)

\bibitem{Melnik1970}
Mel'nik, I.I.: On varieties and lattices of varieties of semigroups.
In: Investigations in Algebra, vol.~2, pp.~47--57. Saratov State
University, Saratov (1970) (in Russian)

\bibitem{Plonka1967}
P{\l}onka, J.: On a method of construction of abstract algebras. Fund. Math. \textbf{61}(2), 183--189 (1967)

\bibitem{Plonka1969}
P{\l}onka, J.: On equational classes of abstract algebras defined by regular equations. Fund. Math. \textbf{64}(2), 241--247 (1969)

\bibitem{Ren2025I}
Ren, M.M., Liu, J.Y., Zeng, L.L., Chen, M.L.: The finite basis problem for additively idempotent semirings of order four, I. Semigroup Forum \textbf{110}, 422--457 (2025)

\bibitem{Ren2025III}
Ren, M.M., Liu, Z.X., Yue, M.Y., Chen, Y.Z.: The finite basis problem for additively idempotent semirings of order four, III. Semigroup Forum \textbf{112}(2), 541--573 (2026)

\bibitem{Ren2025IV}
Ren, M.M., Yue, M.Y., Yuan, M.Y., Lyu, S.M., Yang, C.Y., Yu, T.: The finite basis problem for additively idempotent semirings of order four, IV. Preprint \href{https://arxiv.org/abs/2609.32152}{arXiv:2609.32152} (2026)

\bibitem{RenZhaoWang2017}
Ren, M.M., Zhao, X.Z., Wang, A.F.: On the varieties of ai-semirings satisfying $x^3 \approx x$. Algebra Universalis \textbf{77}(4), 395--408 (2017)

\bibitem{ShaoRen2015}
Shao, Y., Ren, M.M.: On the varieties generated by ai-semirings of order two. Semigroup Forum \textbf{91}, 171--184 (2015)

\bibitem{Shaprynskii2024}
Shaprynski\u{\i}, V.Yu.: Semiring identities in the semigroup $B_0$. Semigroup Forum \textbf{109}, 693--705 (2024)

\bibitem{Shaprynskii2026}
Shaprynski\u{\i}, V.Yu.: Semiring identities in the semigroup $B_2$. Preprint \href{https://arxiv.org/abs/2604.01706}{arXiv:2604.01706} (2026)

\bibitem{Volkov2001}
Volkov, M.V.: The finite basis problem for finite semigroups. Sci. Math. Jpn. \textbf{53}(1), 171--199 (2001)

\bibitem{Volkov2021}
Volkov, M.V.: Semiring identities of the Brandt monoid. Algebra Universalis \textbf{82}, 42 (2021)

\bibitem{WangWangLiYin2026}
Wang, A.F., Wang, L.L., Li, P., Yin, Q.R.: On the variety generated by all semirings of order two. Algebra Universalis \textbf{87}(3), 25 (2026)

\bibitem{Yue2025OrderFour}
Yue, M.Y., Ren, M.M., Zeng, L.L., Shao, Y.: The finite basis problem for additively idempotent semirings of order four, II. Algebra Universalis \textbf{86}, 33 (2025)

\bibitem{Yue2026}
Yue, M.Y., Ren, M.M., Gao, Z.D.: Two nonfinitely-based additively idempotent semirings of order four. Int. J. Algebra Comput. (2026). \href{https://doi.org/10.1142/S0218196726500414}{https://doi.org/10.1142/S0218196726500414}

\bibitem{Zhao2020}
Zhao, X.Z., Ren, M.M., Crvenkovi{\'c}, S., Shao, Y., Dapi{\'c}, P.: The variety generated by an ai-semiring of order three. Ural Math. J. \textbf{6}(2), 117--132 (2020)

\end{thebibliography}
}
\end{document}